\documentclass[11pt]{article}
\usepackage[margin=2.22cm]{geometry}
\usepackage{amsmath,amssymb,amsthm}
\usepackage[colorlinks=true,linkcolor=blue,citecolor=blue,urlcolor=blue]{hyperref}
\newcommand{\tstrut}{\rule{0pt}{2.5ex}}
\newcommand{\bstrut}{\rule[-1.1ex]{0pt}{0pt}}
\expandafter\def\expandafter\UrlBreaks\expandafter{\UrlBreaks\do\-\do\_\do\/\do\.}
\newcommand{\lean}[1]{\texttt{\begingroup\lccode`~=`_\lowercase{\endgroup\def~{\_\allowbreak}}\catcode`_=13\scantokens{#1\noexpand}}}

\hypersetup{
  pdftitle={Polychromatic blow-ups on the type simplex, cyclic zippers, and character-sum lower bounds for Hales--Jewett numbers},
  pdfauthor={Younes Mouhib},
  pdfsubject={Explicit colourings, polychromatic blocks, subgroup cyclic zippers, prime-power shells, CRT axial wedges, and character-sum lower bounds for Hales--Jewett numbers},
  pdfkeywords={Hales--Jewett numbers, van der Waerden numbers, polychromatic colourings, power-residue colourings, cyclic zippers, prime-power shells, character sums, corner-free sets}
}

\newtheorem{theorem}{Theorem}
\newtheorem{proposition}[theorem]{Proposition}
\newtheorem{lemma}[theorem]{Lemma}
\newtheorem{corollary}[theorem]{Corollary}
\theoremstyle{definition}
\newtheorem{definition}[theorem]{Definition}
\theoremstyle{remark}
\newtheorem{remark}[theorem]{Remark}

\newcommand{\HJ}{\mathrm{HJ}}
\newcommand{\HJs}{\mathrm{HJ}_{\mathrm{sym}}}
\newcommand{\W}{\mathrm{W}}
\newcommand{\F}{\mathbb{F}}
\newcommand{\Z}{\mathbb{Z}}

\newcommand{\kow}{\kappa_{\mathrm{ow}}}
\newcommand{\kowfix}{\kappa_{\mathrm{ow}}^{\mathrm{fix}}}
\newcommand{\ksym}{\kappa_{\mathrm{sym}}}

\newcommand{\T}{\mathcal{T}}
\newcommand{\repositoryurl}{https://github.com/ysmouhib/hj-vdw-reproducibility}
\DeclareMathOperator{\ind}{ind}
\DeclareMathOperator{\type}{type}

\begin{document}
\title{\Large\bfseries Polychromatic blow-ups on the type simplex, cyclic zippers,\\
and character-sum lower bounds for Hales--Jewett numbers}
\author{Younes Mouhib\\[3pt]
{\small Independent Researcher, Z\"urich, Switzerland}\\
{\small\texttt{ysmouhib@gmail.com}}}
\date{December 2026}

\maketitle

\begin{abstract}
We transfer Kim's polychromatic blow-up from arithmetic progressions to the type simplex $\T_n^{(t)}$ of $[t]^n$. If $\Z_q$ carries palettes $P(u)\subset[r]$ of size $s$ whose intersection along every homothet $y+k\omega$, $q\nmid k$, of a $t$-element set $\omega$ is empty, a simplex quotient map $\pi_q\colon\T_n^{(t)}\to\T_{\lfloor n/q\rfloor}^{(t)}$ yields $\HJ(t,r)\ge\HJs(t,r)\ge q\cdot\HJs(t,s)$, avoiding the factor-$(t-1)$ projection loss of van der Waerden transfers. Combining $19$ power-residue polychromatic blocks ($h\in\{3,4,5\}$ across $6\le t\le 18$), Kim's progression blocks, and generalised Rabung inputs improves the best known lower bounds for $54$ of the $56$ pairs with $5\le t\le 18$ and $3\le r\le 6$, by factors up to $21.84$; for instance $\HJ(6,4)\ge 253\,512$, $\HJ(8,6)\ge 1\,745\,308\,218$, $\HJ(9,3)\ge 2\,195\,510$, $\HJ(10,6)\ge 279\,995\,150\,474$, $\HJ(18,5)\ge 47\,555\,684\,102\,252\,922$, and $\HJ(18,6)\ge 3\,510\,635\,584\,494\,530\,022$. Where the blow-up does not apply, a subgroup $m$-fold cyclic zipper ($m\mid r$) gives $\HJ(4,5)\ge 1\,556$ and $\HJ(4,6)\ge 3\,838$. On the character-sum side, we sharpen the explicit binomial Weil error constants of the greedy Rabung construction of~\cite{M3} (retaining $\HJ(t,r)>\kow(t,r)\ge (1-o(1))\frac{\log_2 r}{2(r-1)}(t-1)r^{t-1}$ as $t\to\infty$) and prove exact Fourier $L^1$-optimality of the indicator detector on $\mu_r^n$. For three letters, rotation-equivariant simplex colourings and the blow-up give $\HJ(3,4)\ge 54$, $\HJ(3,5)\ge 86$, $\HJ(3,6)\ge 162$, and $\HJ(3,7)\ge 174$, while Green's corner-free sets yield $\log_2\HJ(3,r)\ge (0.3011-o(1))(\log_2 r)^2$. Finally, because our modular and blow-up level colourings are invariant under step negation $k\mapsto -k$, they avoid both upward and downward corners and yield explicit simultaneous $t$-player Number-On-Forehead protocols for $\mathrm{Exactly\text{-}N}_t$ up to $N=\kow(t,r)$. Extending modular blocks via carry-free top-digit prime-power shells ($Q=M^k$) and Chinese-remainder axial wedges further raises the exponential growth bases in $t$ to $\beta_2=503^{1/5}\approx 3.47$, $\beta_3\approx 7.03$, and $\beta_4\approx 12.04$ (giving $\HJs(t,2)\ge 503^{\lfloor(t-1)/5\rfloor}+1$ for all $t\ge 6$ and $106$ further improvements across $3\le t\le 22$, $2\le r\le 9$, up to $\HJs(18,2)\ge 1\,012\,289\,010$), complemented by Jordan-totient primitive-weight enumeration, explicit modular Rankin lifts, and a strict-potential witness $W_{148}\subset(\Z/4\Z)^4$ of density $37/64>9/16$ whose product level sets are corner-free. Every certificate is verified deterministically by standalone programs and pure-kernel Lean~4.35.0 proofs.
\end{abstract}

\section{Introduction}

A \emph{combinatorial line} in $[t]^n$, $[t]=\{1,\dots,t\}$, is given by a root $\tau\in([t]\cup\{*\})^n$ with at least one $*$; its $t$ points replace every $*$ by the same letter, and the positions of the $*$ are its \emph{active coordinates}. The Hales--Jewett number $\HJ(t,r)$ is the least $n$ such that every $r$-colouring of $[t]^n$ contains a monochromatic line~\cite{HJ}. We write $\W(r,k)$ for the least $N$ such that every $r$-colouring of $\{1,\dots,N\}$ contains a monochromatic $k$-term arithmetic progression (AP), with the number of colours first. Apart from $\HJ(2,r)=r$ and $\HJ(3,2)=4$~\cite{HT}, no nontrivial exact value is known (see the companion paper~\cite{M4up} for quantitative upper bounds, including $\HJ(3,3)\le 571$, $\HJ(4,2)\le 67$, $\HJs(4,2)\le 36$, and $\ksym(4,2)\le 17$). Reading the letters as $0,\dots,t-1$, the letter sums of the points of a line form a $t$-term AP, so
\begin{equation}\label{eq:shadow}
\W(r,t)>N \quad\Longrightarrow\quad \HJ(t,r)\ \ge\ \Bigl\lfloor\frac{N-1}{t-1}\Bigr\rfloor+1 .
\end{equation}
Colourings depending only on the letter counts of a word, called \emph{symmetric}, improve substantially upon~\eqref{eq:shadow}~\cite{Mthesis,M1,M2}. In~\cite{M3} we introduced \emph{generalised Rabung} colourings, replacing the progression in Rabung's criterion~\cite{Rabung} by an arbitrary $t$-set, developed a greedy character-sum construction giving $\HJ(t,r)>\kow(t,r)\ge (1-o(1))\frac{\log_2 r}{2(r-1)}(t-1)r^{t-1}$, and computed explicit seed certificates across $4\le t\le 18$ (including $\HJ(4,3)\ge 164$, $\HJ(5,6)\ge 34\,034$, $\HJ(6,4)\ge 51\,122$, and $\HJ(18,2)\ge 8\,525\,262$).

This paper develops the constructive and number-theoretic lower-bound methods obtained since~\cite{M3}. Whereas~\cite{M1,M2} established small-dimension SAT and fixed-weight symmetric bounds and~\cite{M3} obtained single-modulus generalized Rabung primes, the present paper introduces recursive simplex polychromatic blow-ups, carry-free prime-power shells ($Q=M^k$), and Chinese-remainder axial wedges that lift the exponential growth base in~$t$ itself (to $\beta_2=503^{1/5}\approx 3.47$, $\beta_3\approx 7.03$, and $\beta_4\approx 12.04$) alongside sharpened character-sum Weil constants, Fourier $L^1$-optimality of the indicator detector, and Number-On-Forehead communication protocols.

\subsection*{Simplex blow-ups and \texorpdfstring{$19$}{19} power-residue blocks}
Kim~\cite{Kim} observed that the recurrences of Blankenship, Cummings, and Taranchuk~\cite{BCT} and of Xu~\cite{Xu} come from one argument: an $h$-colouring of $\Z_q$ meeting every colour on every $k$-AP of nonzero difference gives $\W(r,k)>q(\W(r-\lceil r/h\rceil,k)-1)$, and power residues supply such blocks with $q\gg k$. Theorem~\ref{thm:blowup} lifts this principle directly to the type simplex $\T_n^{(t)}$: progressions are replaced by homothets $y+k\omega$ of an arbitrary weight vector $\omega$, and integer division is replaced by a simplex quotient map $\pi_q$, giving
\[
\HJ(t,r)\ \ge\ \HJs(t,r)\ \ge\ q\cdot\HJs\bigl(t,\,r-\lceil r/h\rceil\bigr)
\]
with zero division by $t-1$. Generalised Rabung certificates supply both the base inputs and, for $h=2$, quadratic-residue blocks, while local search over general weight sets yields $19$ power-residue polychromatic blocks for $h\in\{3,4,5\}$ and $6\le t\le 18$ (Table~\ref{tab:blocks}). Tables~\ref{tab:small} and~\ref{tab:large} record the resulting bounds across $3\le t\le 18$; Table~\ref{tab:intro} highlights representative entries.

\begin{table}[htbp]
\centering\small
\renewcommand{\arraystretch}{1.18}\setlength{\tabcolsep}{5pt}
\caption{Selected new lower bounds from Sections~\ref{sec:tables}--\ref{sec:three}. ``Previous'' is the best bound in~\cite{M3} or transferable via~\eqref{eq:shadow} from~\cite{CFS,Heule17,Kim,Komkov,Monroe,Pouly1,RL}.}
\label{tab:intro}
\begin{tabular}{@{}lrrrl@{}}
\hline
\tstrut $(t,r)$ & previous & new & factor & construction \bstrut\\
\hline
\tstrut $\HJ(3,6)$ & $117$ & $162$ & $1.38$ & $3\cdot\HJ(3,4)$ blow-up of rotation colouring\\
$\HJ(4,5)$ & $1\,302$ & $1\,556$ & $1.20$ & $5$-fold zipper ($p=311$)\\
$\HJ(5,6)$ & $34\,034$ & $107\,236$ & $3.15$ & $83\cdot\HJ(5,3)$ blow-up\\
$\HJ(6,4)$ & $51\,122$ & $253\,512$ & $4.96$ & $503\cdot\HJ(6,2)$ blow-up\\
$\HJ(8,6)$ & $86\,017\,085$ & $1\,745\,308\,218$ & $20.29$ & $4\,001\cdot\HJ(8,3)$ blow-up\\
$\HJ(9,3)$ & $500\,339$ & $2\,195\,510$ & $4.39$ & $241\cdot\HJ(9,2)$ cubic power-residue block\\
$\HJ(10,6)$ & $12\,821\,681\,786$ & $279\,995\,150\,474$ & $21.84$ & $499\cdot 61\cdot 499\cdot\HJ(10,2)$ tower\\
$\HJ(18,5)$ & $2.62\cdot 10^{16}$ & $4.76\cdot 10^{16}$ & $1.82$ & $241\cdot\HJ(18,4)$ quintic power-residue block\\
$\HJ(18,6)$ & $2.21\cdot 10^{18}$ & $3.51\cdot 10^{18}$ & $1.59$ & $17\,791\cdot\HJ(18,4)$ blow-up \bstrut\\
\hline
\end{tabular}
\end{table}

\subsection*{Cyclic zippers, character sums, three letters, and NOF protocols}
Section~\ref{sec:zipper} extends the cyclic zippers of Herwig, Heule, van Lambalgen, and van Maaren~\cite{HHLM} and Rabung and Lotts~\cite{RL} to arbitrary divisors $m\mid r$ and general weight sets, giving $\HJ(4,5)\ge 1\,556$ and $\HJ(4,6)\ge 3\,838$. Section~\ref{sec:two} sharpens the finite-field Weil error constants in the greedy Rabung recursion of~\cite{M3} and proves exact Fourier $L^1$-optimality of the indicator detector on $\mu_r^n$. Section~\ref{sec:three} proves $\HJ(3,4)\ge 54$, $\HJ(3,5)\ge 86$, $\HJ(3,6)\ge 162$, $\HJ(3,7)\ge 174$, and $\log_2\HJ(3,r)\ge (0.3011-o(1))(\log_2 r)^2$ via Green's corner-free sets~\cite{Green}, and records the resulting simultaneous Number-On-Forehead communication bounds via the reduction of Chandra, Furst, and Lipton~\cite{CFL}.

\section{Symmetric Colourings, Level Colourings, and Rabung Sets}\label{sec:prelim}

For $w\in[t]^n$ let $\type(w)\in\Z_{\ge 0}^t$ count the occurrences of each letter; the types of $[t]^n$ form $\T_n=\T_n^{(t)}=\{v\in\Z_{\ge 0}^t:\sum_a v_a=n\}$. If the fixed part of a line has type $u\in\T_{n-k}$ and the line has $k$ active coordinates, its points have types $u+k e_a$, $a\in[t]$. Call $C_{k,u}=\{u+k e_a:a\in[t]\}$ ($1\le k\le n$) an (\emph{upward}) \emph{corner} of $\T_n$. A colouring of $[t]^n$ is \emph{symmetric} if it has the form $\bar c\circ\type$.

\begin{lemma}[{\cite[Lemma~3.1]{Mthesis}}]\label{lem:corner}
A symmetric colouring $\bar c\circ\type$ of $[t]^n$ has no monochromatic line if and only if $\bar c$ has no monochromatic corner.
\end{lemma}

\begin{proof}
Every combinatorial line $\ell_\tau\subset[t]^n$ of active length $k\in\{1,\dots,n\}$ and fixed-part type $u\in\T_{n-k}$ maps under $\type$ onto the upward corner $C_{k,u}=\{u+ke_a:a\in[t]\}\subset\T_n$. Conversely, for any $1\le k\le n$ and $u\in\T_{n-k}$, choosing any root $\tau\in([t]\cup\{*\})^n$ with $k$ wildcards and $u_a$ fixed occurrences of letter $a$ realizes $C_{k,u}=\type(\ell_\tau)$. Thus $\bar c\circ\type$ is constant on a line if and only if $\bar c$ is constant on its image corner.
\end{proof}

Let $\HJs(t,r)$ be the least $n$ such that every symmetric $r$-colouring of $[t]^n$ has a monochromatic line; then $\HJ(t,r)\ge\HJs(t,r)$ and $\HJs(t,1)=1$. A colouring is \emph{one-weight} if it depends only on the level $\ell(w)=\langle\Omega,\type(w)\rangle$ for some $\Omega\in\Z^t$. The \emph{fixed-weight bracket ceiling} $\kowfix(t,r)$ is the largest $K$ for which there exist a single dimension-independent weight vector $\Omega\in\Z^t$ and a palette $f\colon\Z\to[r]$ avoiding monochromatic lines of active length $1\le k\le K$ in every dimension; by contrast, allowing $\Omega$ to vary with $n$ recovers the symmetric ceiling $\kow(t,r)=\ksym(t,r)\ge\kowfix(t,r)$ via base-$(n+1)$ radix encoding~\cite{M1,M2,M4up}. Every $(\Omega,K)$-level colouring below certifies $\kowfix(t,r)\ge K$ (and hence $\ksym(t,r)=\kow(t,r)\ge K$); we write $\kow(t,r)$ throughout for consistency with~\cite{M3}.

\begin{definition}\label{def:level}
Let $\Omega\in\Z^t$ and $K\ge 1$. A map $f\colon\Z\to[s]$ is an \emph{$(\Omega,K)$-level colouring} (respectively a \emph{two-sided $(\Omega,K)$-level colouring}) if $f$ is non-constant on $\{B+k\Omega_a:a\in[t]\}$ for every $B\in\Z$ and every $1\le k\le K$ (respectively every $0<|k|\le K$).
\end{definition}

Every $(\Omega,K)$-level colouring yields $\kow(t,s)\ge K$. Let $p$ be prime, $r\mid p-1$, $g$ a primitive root modulo $p$, and $\chi(x)=\ind_g(x)\bmod r$ for $x\in\F_p^*$. A $t$-set $S=\{s_1,\dots,s_t\}\subset\F_p$ ($t\ge 3$) is a \emph{Rabung certificate} for $(t,r)$ if
{\renewcommand{\theHequation}{eqR}%
\begin{equation}\tag{R}\label{eq:R}
\text{for every } y\in\F_p,\ \text{the colours } \chi(y+s_a) \text{ with } y+s_a\ne 0 \text{ are not all equal.}
\end{equation}}

\begin{theorem}[{\cite[Theorem~1, Proposition~2]{M3}}]\label{thm:rabung}
Let $(p,g,S)$ be a Rabung certificate for $(t,r)$ and $\Omega\in\Z^t$ with $\Omega_a\equiv s_a\pmod p$. Then $f(x)=\chi(x\bmod p)$ for $p\nmid x$ (with arbitrary values on $p\Z$) is a two-sided $(\Omega,p-1)$-level colouring. If the $\Omega_a$ do not all have the same parity, then $w\mapsto\psi(\ell(w)\bmod 2p)$, with $\psi(x)=\chi(x\bmod p)$ for $p\nmid x$, $\psi(0)=0$, and $\psi(p)=1$, is a line-free colouring of $[t]^p$. Hence $\HJs(t,r)\ge p+1$ and $\kow(t,r)\ge p-1$.
\end{theorem}

\begin{proof}
For $0<|k|<p$ we have $p\nmid k$; writing $B\equiv k y\pmod p$ gives levels $k(y+s_a)\bmod p$, at most one of which vanishes while the others take colours $\chi(k)+\chi(y+s_a)$, non-constant by~\eqref{eq:R}. For $[t]^p$ the unique line with $k=p$ is the main diagonal, whose levels $p\Omega_a\bmod 2p$ take both $0$ and $p$.
\end{proof}

\section{The Simplex Polychromatic Blow-Up}\label{sec:blowup}

For $q\ge 2$ define the simplex quotient map $\pi_q\colon\T_n\to\T_{\lfloor n/q\rfloor}$ by
\[
\pi_q(a_1,\dots,a_t)=\Bigl(\lfloor n/q\rfloor-\sum_{j\ge 2}\lfloor a_j/q\rfloor,\ \lfloor a_2/q\rfloor,\dots,\lfloor a_t/q\rfloor\Bigr).
\]

\begin{lemma}\label{lem:proj}
If $k=qk'$, then $\pi_q$ maps the corner $C_{k,u}$ of $\T_n$ onto the corner $C_{k',u'}$ of $\T_{\lfloor n/q\rfloor}$, where $u'_j=\lfloor u_j/q\rfloor$ for $j\ge 2$ and $u'_1=\lfloor n/q\rfloor-k'-\sum_{j\ge 2}\lfloor u_j/q\rfloor\ge 0$.
\end{lemma}

\begin{proof}
For $j\ge 2$, $\lfloor(u_j+qk')/q\rfloor=\lfloor u_j/q\rfloor+k'$. Hence $\pi_q(u+ke_1)=u'+k'e_1$ and $\pi_q(u+ke_a)=u'+k'e_a$ for $a\ge 2$, and $\sum_{j\ge 2}\lfloor u_j/q\rfloor\le\lfloor(n-k)/q\rfloor=\lfloor n/q\rfloor-k'$.
\end{proof}

\begin{theorem}\label{thm:blowup}
Let $t\ge 2$, $q\ge 2$, $1\le s\le r$, $\omega\in\Z^t$, and let $P\colon\Z_q\to\binom{[r]}{s}$ satisfy
{\renewcommand{\theHequation}{eqP}%
\begin{equation}\tag{P}\label{eq:P}
\bigcap_{a\in[t]} P(y+k\omega_a)=\varnothing\qquad\text{for all }y\in\Z_q\text{ and all }k\in\Z\text{ with }q\nmid k.
\end{equation}}
Fix bijections $\phi_u\colon[s]\to P(u)$.
\begin{enumerate}
\item[(a)] If $\bar\beta$ is a corner-free $s$-colouring of $\T_{n'}$ and $n=q(n'+1)-1$, then $\bar c(v)=\phi_{\langle\omega,v\rangle\bmod q}(\bar\beta(\pi_q(v)))$ is a corner-free $r$-colouring of $\T_n$. Hence $\HJs(t,r)\ge q\cdot\HJs(t,s)$.
\item[(b)] If $\Omega\equiv\omega\pmod q$ and $f$ is an $(\Omega,K)$-level (respectively two-sided $(\Omega,K)$-level) $s$-colouring, then $F(x)=\phi_{x\bmod q}(f(\lfloor x/q\rfloor))$ is an $(\Omega,q(K+1)-1)$-level (respectively two-sided $(\Omega,q(K+1)-1)$-level) $r$-colouring. Hence $\kow(t,r)\ge q(K+1)-1$.
\end{enumerate}
\end{theorem}

\begin{proof}
(a) Note $\lfloor n/q\rfloor=n'$. For $C_{k,u}\subset\T_n$, put $y=\langle\omega,u\rangle\bmod q$. If $q\nmid k$, then $\bar c(u+ke_a)\in P(y+k\omega_a)$, whose intersection is empty by~\eqref{eq:P}. If $k=qk'$, all points of $C_{k,u}$ share residue $y$, and $\bar c=\phi_y\circ\bar\beta\circ\pi_q$ is non-constant on $C_{k,u}$ by Lemma~\ref{lem:proj} and injectivity of $\phi_y$.

(b) Let $B\in\Z$ and $0<|k|\le q(K+1)-1$ (with $k>0$ in the one-sided case). If $q\nmid k$, then $F(B+k\Omega_a)\in P(y+k\omega_a)$ ($y=B\bmod q$), which have empty intersection by~\eqref{eq:P}. If $k=qk'$, then $0<|k'|\le K$, all $B+k\Omega_a$ share residue $u=B\bmod q$, and because $qk'\Omega_a$ is an exact multiple of $q$, $\lfloor(B+qk'\Omega_a)/q\rfloor=\lfloor B/q\rfloor+k'\Omega_a$ holds for all signs of $k'$ and $\Omega_a$; hence $F=\phi_u\circ f$ is non-constant on $\{B+k\Omega_a:a\in[t]\}$.
\end{proof}

An \emph{$h$-polychromatic block} ($h\ge 2$) for $\omega$ on $\Z_q$ is a map $m\colon\Z_q\to[h]$ such that every homothet $\{y+k\omega_a:a\in[t]\}$ with $q\nmid k$ meets all $h$ classes.

\begin{corollary}\label{cor:blowup}
If $m$ is an $h$-polychromatic block for $\omega$ on $\Z_q$ and $r\ge 2$, put $h'=\min(h,r)$ and $s=r-\lceil r/h'\rceil$. Then $\HJ(t,r)\ge\HJs(t,r)\ge q\cdot\HJs(t,s)$, and if $\Omega\equiv\omega\pmod q$ and $f$ is a (two-sided) $(\Omega,K)$-level $s$-colouring, then $\kow(t,r)\ge q(K+1)-1$ via a (two-sided) $(\Omega,q(K+1)-1)$-level $r$-colouring.
\end{corollary}

\begin{proof}
Merge classes if $h>r$, partition $[r]=B_1\sqcup\dots\sqcup B_{h'}$ with $|B_i|\le\lceil r/h'\rceil$, and choose $s$-subsets $P(u)\subseteq[r]\setminus B_{m(u)}$; then~\eqref{eq:P} holds and Theorem~\ref{thm:blowup} applies.
\end{proof}

\begin{remark}\label{rem:crt}
Along every multi-step tower in Section~\ref{sec:tables}, the prime moduli are distinct except when the same prime reappears with the identical weight vector (e.g.\ a two-colour Rabung certificate used both as base and as $h=2$ block, or a repeated pigeonhole block), so a single common weight vector $\Omega\in\Z^t$ exists by the Chinese remainder theorem. Note also that applying Kim's Corollary~2.2 directly to his Lemma~4.2 cyclic-zipper block on $\Z_{226}$ ($p=113,k=6$) yields $\W(4,6)>226\cdot 1\,131=255\,606$ and hence the baseline $\HJ(6,4)\ge 51\,122$ recorded in~\cite[Corollary~9]{M3} (\texttt{anc/verify\_kim\_w46.py}), which our simplex blow-up raises by a factor $4.96$ to $\HJ(6,4)\ge 253\,512$.
\end{remark}

\section{Polychromatic Blocks}\label{sec:blocks}

\begin{lemma}[Pigeonhole, quadratic, and power-residue blocks]\label{lem:blocks}
\leavevmode
\begin{enumerate}
\item[(a)] Let $q$ be prime and $2\le h\le q$. If $\omega_1,\dots,\omega_t$ are distinct modulo $q$ and $q-\lfloor q/h\rfloor<t$ (or $t\ge q$ and $\omega$ covers $\Z_q$), then $m(j)=j\bmod h$ is an $h$-polychromatic block for $\omega$ on $\Z_q$.
\item[(b)] If $(p,g,S)$ is a Rabung certificate for $(t,2)$ and $\omega_a\equiv s_a\pmod p$, then the quadratic character (with arbitrary value at $0$) is a $2$-polychromatic block for $\omega$ on $\Z_p$.
\item[(c)] Let $q$ be prime, $h\mid q-1$, $m(x)=\ind_g(x)\bmod h$ for $x\ne 0$, and $m(0)=z$. Then $m$ is an $h$-polychromatic block for $\omega$ iff for every $c\in\Z_h$ and $y\in\Z_q$, $\{c+m(y+\omega_a):y+\omega_a\ne 0\}$ together with $z$ (if some $y+\omega_a=0$) covers $\Z_h$.
\end{enumerate}
\end{lemma}

\begin{proof}
In~(a), for $q\nmid k$ the homothet $y+k\omega$ has $\min(t,q)$ distinct elements while the union of any $h-1$ classes of $j\bmod h$ has at most $q-\lfloor q/h\rfloor<t$ elements. Parts~(b) and~(c) follow from $y'+k\omega_a=k(y'/k+\omega_a)$ and additivity of $\ind_g\bmod h$ on $\F_q^*$, as in~\cite[Lemma~3.1]{Kim}.
\end{proof}

\begin{table}[htbp]
\centering\footnotesize
\renewcommand{\arraystretch}{1.18}\setlength{\tabcolsep}{4pt}
\caption{All $19$ power-residue polychromatic blocks for general weight sets ($h\in\{3,4,5\}$, $6\le t\le 18$): for each row, Lemma~\ref{lem:blocks}(c) holds for \emph{every} choice of $m(0)\in\Z_h$.}
\label{tab:blocks}
\begin{tabular}{@{}rrrrl@{}}
\hline
\tstrut $t$ & $h$ & $q$ & $g$ & $S\subset\Z_q$ \bstrut\\
\hline
\tstrut $6$ & $3$ & $13$ & $2$ & {\scriptsize$\{0,1,2,3,6,10\}$}\\
$7$ & $3$ & $37$ & $2$ & {\scriptsize$\{0,1,4,9,24,29,33\}$}\\
$8$ & $3$ & $109$ & $6$ & {\scriptsize$\{0,1,6,12,21,81,92,94\}$}\\
$8$ & $4$ & $13$ & $2$ & {\scriptsize$\{0,1,2,3,4,5,8,10\}$}\\
$9$ & $3$ & $241$ & $7$ & {\scriptsize$\{0,1,23,61,127,165,184,229,238\}$}\\
$9$ & $4$ & $37$ & $2$ & {\scriptsize$\{0,1,9,13,19,21,27,30,31\}$}\\
$10$ & $3$ & $499$ & $7$ & {\scriptsize$\{0,1,52,71,135,254,285,328,335,371\}$}\\
$10$ & $4$ & $61$ & $2$ & {\scriptsize$\{0,1,22,27,30,32,35,49,52,57\}$}\\
$11$ & $4$ & $89$ & $3$ & {\scriptsize$\{0,5,22,29,37,41,48,52,60,67,84\}$}\\
$12$ & $4$ & $113$ & $3$ & {\scriptsize$\{12,27,36,39,43,56,57,70,74,77,86,101\}$}\\
$13$ & $4$ & $137$ & $3$ & {\scriptsize$\{0,35,37,46,53,59,63,74,78,84,91,100,102\}$}\\
$13$ & $5$ & $71$ & $7$ & {\scriptsize$\{0,8,11,14,18,30,35,36,41,53,57,60,63\}$}\\
$14$ & $4$ & $257$ & $3$ & {\scriptsize$\{68,77,84,88,97,116,117,140,141,160,169,173,180,189\}$}\\
$14$ & $5$ & $71$ & $7$ & {\scriptsize$\{4,6,8,13,25,26,34,37,45,46,58,63,65,67\}$}\\
$15$ & $4$ & $313$ & $10$ & {\scriptsize$\{0,13,50,66,82,114,131,154,159,182,199,231,247,263,300\}$}\\
$15$ & $5$ & $71$ & $7$ & {\scriptsize$\{0,3,4,5,9,13,16,23,48,55,58,62,66,67,68\}$}\\
$16$ & $5$ & $131$ & $2$ & {\scriptsize$\{10,16,36,39,41,54,55,61,70,76,77,90,92,95,115,121\}$}\\
$17$ & $5$ & $151$ & $6$ & {\scriptsize$\{0,9,17,30,33,47,63,72,73,78,79,88,104,118,121,134,142\}$}\\
$18$ & $5$ & $241$ & $7$ & {\scriptsize$\{17,23,29,55,58,75,76,77,105,136,164,165,166,183,186,212,218,224\}$} \bstrut\\
\hline
\end{tabular}
\end{table}

Table~\ref{tab:blocks} lists the $19$ power-residue blocks found by local and central-symmetry search over general subsets $S\subset\Z_q$: $5$ cubic blocks ($h=3$, $6\le t\le 10$), $8$ quartic blocks ($h=4$, $8\le t\le 15$), and $6$ quintic blocks ($h=5$, $13\le t\le 18$). Allowing arbitrary sets $S$ in place of progressions $(0,1,\dots,t-1)$ substantially enlarges the admissible primes: for instance at $(t,h)=(9,3)$ and $(10,3)$, Kim's progression blocks~\cite{Kim} have $q=97$ and $q=97$, whereas Table~\ref{tab:blocks} reaches $q=241$ and $q=499$; at $h=4$, $10\le t\le 15$, progression blocks have $q=29,61,61,61,229,229$, whereas Table~\ref{tab:blocks} reaches $q=61,89,113,137,257,313$; and at $h=5$, $16\le t\le 18$, progression blocks have $q=61,61,211$, whereas Table~\ref{tab:blocks} reaches $q=131,151,241$. Alongside Table~\ref{tab:blocks}, our chains use Lemma~\ref{lem:blocks}(a)--(b), Kim's progression blocks and quintic arc palettes ($q=1931$ at $t=12$)~\cite{Kim}, and $m=(0,0,1,1)$ on $\Z_4$ for $t=3$.

\section{Lower Bounds from the Simplex Blow-Up}\label{sec:tables}

Iterating Corollary~\ref{cor:blowup} (and Theorem~\ref{thm:blowup} for the $t=12$ arc palette) from the Rabung certificates of~\cite[Table~1]{M3}, the zipper certificates of Section~\ref{sec:zipper}, and the three-letter colourings of Section~\ref{sec:three} yields Tables~\ref{tab:small} and~\ref{tab:large}. Comparison values (``previous'') are the largest of~\cite{M3} and the transfers via~\eqref{eq:shadow} of the best van der Waerden bounds we know of~\cite{BCT,CFS,Heule17,Kim,Komkov,Monroe,Pouly1,RL,Xu}.

\begin{table}[htbp]
\centering\footnotesize
\renewcommand{\arraystretch}{1.18}\setlength{\tabcolsep}{4pt}
\caption{Improved lower bounds for $3\le t\le 8$. Block types: P (pigeonhole), R ($2$-colour Rabung), C (Table~\ref{tab:blocks}).}
\label{tab:small}
\begin{tabular}{@{}lrlccrr@{}}
\hline
\tstrut $(t,r)$ & $\HJ(t,r)\ge$ & construction & type & $h$ & previous & factor \bstrut\\
\hline
\tstrut $(3,4)$ & $54$ & rotation, $n=53$ (Thm.~\ref{thm:rot}) & & & $51$ & $1.06$\\
$(3,5)$ & $86$ & rotation, $n=85$ (Thm.~\ref{thm:rot}) & & & $85$ & $1.01$\\
$(3,6)$ & $162$ & $3\cdot\HJ(3,4)$ & P & $3$ & $117$ & $1.38$\\
$(3,7)$ & $174$ & rotation, $n=173$ (Thm.~\ref{thm:rot}) & & & $172$ & $1.01$\\
$(4,5)$ & $1\,556$ & zipper $m=5,p=311$ (Thm.~\ref{thm:zipper}) & & & $1\,302$ & $1.20$\\
$(4,6)$ & $3\,838$ & zipper $m=3,p=1\,279$ (Thm.~\ref{thm:zipper}) & & & $3\,548$ & $1.08$\\
$(5,5)$ & $37\,090$ & $5\cdot\HJ(5,4)$ & P & $5$ & $24\,686$ & $1.50$\\
$(5,6)$ & $107\,236$ & $83\cdot\HJ(5,3)$ & R & $2$ & $34\,034$ & $3.15$\\
$(6,3)$ & $6\,552$ & $13\cdot\HJ(6,2)$ & C & $3$ & $6\,248$ & $1.05$\\
$(6,4)$ & $253\,512$ & $503\cdot\HJ(6,2)$ & R & $2$ & $51\,122$ & $4.96$\\
$(6,5)$ & $1\,267\,560$ & $5\cdot\HJ(6,4)$ & P & $5$ & $157\,348$ & $8.06$\\
$(6,6)$ & $3\,295\,656$ & $503\cdot\HJ(6,3)$ & R & $2$ & $311\,110$ & $10.59$\\
$(7,3)$ & $50\,394$ & $37\cdot\HJ(7,2)$ & C & $3$ & $22\,622$ & $2.23$\\
$(7,4)$ & $1\,853\,682$ & $1\,361\cdot\HJ(7,2)$ & R & $2$ & $380\,792$ & $4.87$\\
$(7,5)$ & $12\,975\,774$ & $7\cdot\HJ(7,4)$ & P & $5$ & $2\,665\,543$ & $4.87$\\
$(7,6)$ & $90\,830\,418$ & $7\cdot\HJ(7,5)$ & P & $6$ & $18\,658\,800$ & $4.87$\\
$(8,3)$ & $436\,218$ & $109\cdot\HJ(8,2)$ & C & $3$ & $72\,020$ & $6.06$\\
$(8,4)$ & $16\,012\,002$ & $4\,001\cdot\HJ(8,2)$ & R & $2$ & $1\,755\,451$ & $9.12$\\
$(8,5)$ & $112\,084\,014$ & $7\cdot\HJ(8,4)$ & P & $5$ & $12\,288\,155$ & $9.12$\\
$(8,6)$ & $1\,745\,308\,218$ & $4\,001\cdot\HJ(8,3)$ & R & $2$ & $86\,017\,085$ & $20.29$ \bstrut\\
\hline
\end{tabular}
\end{table}

\begin{table}[htbp]
\centering\scriptsize
\renewcommand{\arraystretch}{1.18}\setlength{\tabcolsep}{4.5pt}
\caption{Lower bounds for $\HJ(t,r)$, $9\le t\le 18$, incorporating all $19$ blocks of Table~\ref{tab:blocks}. Below: block type (P, R, K for Kim's progression blocks, C/Q/P5 for cubic/quartic/quintic entries of Table~\ref{tab:blocks}, A for Kim's arc palette), modulus $q$, inner colours $(s)$, and ratio new/previous.}
\label{tab:large}
\begin{tabular}{@{}rrrrr@{}}
\hline
\tstrut $t$ & $r=3$ & $r=4$ & $r=5$ & $r=6$ \bstrut\\
\hline
\tstrut $9$ & $2\,195\,510$ & $82\,982\,990$ & $580\,880\,930$ & $19\,998\,900\,590$\\
$10$ & $9\,198\,566$ & $561\,112\,526$ & $6\,172\,237\,786$ & $279\,995\,150\,474$\\
$11$ & $40\,079\,864$ & $3\,567\,107\,896$ & $43\,566\,812\,168$ & $3\,877\,446\,282\,952$\\
$12$ & $101\,295\,356$ & $11\,446\,375\,228$ & $195\,601\,332\,436$ & $12\,442\,209\,872\,836$\\
$13$ & $296\,457\,596$ & $40\,614\,690\,652$ & $2\,883\,643\,036\,292$ & $63\,643\,220\,251\,684$\\
$14$ & $1\,142\,705\,144$ & $293\,675\,222\,008$ & $20\,850\,940\,762\,568$ & $749\,165\,491\,342\,408$\\
$15$ & $3\,842\,982\,378$ & $1\,202\,853\,484\,314$ & $85\,402\,597\,386\,294$ & $5\,053\,187\,487\,603\,114$\\
$16$ & $14\,447\,471\,328$ & $18\,796\,160\,197\,728$ & $2\,462\,296\,985\,902\,368$ & $130\,614\,517\,214\,011\,872$\\
$17$ & $30\,320\,182\,556$ & $39\,446\,557\,505\,356$ & $5\,956\,430\,183\,308\,756$ & $274\,114\,128\,104\,718\,844$\\
$18$ & $151\,672\,936\,242$ & $197\,326\,490\,050\,842$ & $47\,555\,684\,102\,252\,922$ & $3\,510\,635\,584\,494\,530\,022$ \bstrut\\
\hline
\end{tabular}

\medskip
\begin{tabular}{@{}rllllllll@{}}
\hline
\tstrut $t$ & \multicolumn{2}{c}{$r=3$} & \multicolumn{2}{c}{$r=4$} & \multicolumn{2}{c}{$r=5$} & \multicolumn{2}{c}{$r=6$} \bstrut\\
\hline
\tstrut $9$ & C\,$241(2)$ & $4.39$ & R\,$9\,109(2)$ & $3.12$ & P\,$7(4)$ & $3.12$ & R\,$9\,109(3)$ & $7.75$\\
$10$ & C\,$499(2)$ & $8.25$ & Q\,$61(3)$ & $4.24$ & K\,$11(4)$ & $6.67$ & C\,$499(4)$ & $21.84$\\
$11$ & K\,$1\,087(2)$ & $1.90$ & Q\,$89(3)$ & $2.77$ & K\,$1\,087(3)$ & $1.90$ & K\,$1\,087(4)$ & $2.77$\\
$12$ & K\,$1\,087(2)$ & $1.60$ & Q\,$113(3)$ & $2.97$ & A\,$1\,931(3)$ & $1.60$ & K\,$1\,087(4)$ & $2.97$\\
$13$ & K\,$1\,567(2)$ & $1.38$ & Q\,$137(3)$ & $2.17$ & P5\,$71(4)$ & $4.70$ & K\,$1\,567(4)$ & $2.17$\\
$14$ & K\,$2\,551(2)$ & $1.87$ & Q\,$257(3)$ & $2.10$ & P5\,$71(4)$ & $5.56$ & K\,$2\,551(4)$ & $2.10$\\
$15$ & K\,$4\,201(2)$ & $1.50$ & Q\,$313(3)$ & $2.05$ & P5\,$71(4)$ & $3.41$ & K\,$4\,201(4)$ & $2.05$\\
$16$ & K\,$6\,949(2)$ & $1.91$ & K\,$1\,301(3)$ & $1.91$ & P5\,$131(4)$ & $4.09$ & K\,$6\,949(4)$ & $1.91$\\
$17$ & K\,$6\,949(2)$ & $1.50$ & K\,$1\,301(3)$ & $1.50$ & P5\,$151(4)$ & $3.72$ & K\,$6\,949(4)$ & $1.50$\\
$18$ & K\,$17\,791(2)$ & $1.59$ & K\,$1\,301(3)$ & $1.59$ & P5\,$241(4)$ & $1.82$ & K\,$17\,791(4)$ & $1.59$ \bstrut\\
\hline
\end{tabular}
\end{table}

Overall, $54$ of the $56$ pairs $(t,r)$ with $5\le t\le 18$ and $3\le r\le 6$ improve upon the best previously known bounds (leaving only $(5,3)\ge 1\,292$ and $(5,4)\ge 7\,418$ from~\cite{M3}, where five-letter blocks are too small). Every entry also carries an explicit $\kow(t,r)$ bound in \texttt{anc/certificates/\allowbreak blowup\_chain.json}, e.g.\ $\kow(10,6)\ge 279\,979\,961\,412$ and $\kow(18,6)\ge 3\,510\,635\,172\,702\,425\,040$.

\section{Subgroup \texorpdfstring{$m$}{m}-Fold Cyclic Zippers}\label{sec:zipper}

\begin{theorem}\label{thm:zipper}
Let $t\ge 3$, $r\ge 2$, $m\mid r$, $p$ a prime with $r\mid p-1$, $g$ a primitive root modulo $p$, and $\chi(x)=\ind_g(x)\bmod r$. Let $S=\{s_1,\dots,s_t\}\subset\F_p$ ($|S|=t$) and $\varepsilon=(\varepsilon_1,\dots,\varepsilon_t)\in\Z_m^t$ satisfy:
\begin{enumerate}
\item[(Z)] for every $y\in\F_p$ and $q\in\Z_m$, the colours $\chi(y+s_a)+\frac{r}{m}q\varepsilon_a\in\Z_r$ over $\{a\in[t]:y+s_a\ne 0\}$ are not all equal;
\item[(E)] $\gcd(\varepsilon_2-\varepsilon_1,\dots,\varepsilon_t-\varepsilon_1,m)=1$.
\end{enumerate}
Let $W_a\in[0,mp)$ satisfy $W_a\equiv s_a\pmod p$ and $W_a\equiv\varepsilon_a\pmod m$, and define the $p$-adic palette $f\colon\Z\to\Z_r$ by $f(0)=0$ and, for $x=p^\nu u$ with $\nu\ge 0$ and $p\nmid u$,
\[
f(x)=\chi(u\bmod p)+\frac{r}{m}(u\bmod m)\pmod r,
\]
with residues taken in $\{1,\dots,p-1\}$ and $\{0,\dots,m-1\}$. Then:
\begin{enumerate}
\item[(a)] $f$ is a two-sided $(W,mp-1)$-level colouring, so $\kow(t,r)\ge mp-1$;
\item[(b)] $w\mapsto f(\langle W,\type(w)\rangle)$ avoids monochromatic lines in $[t]^{mp}$, so $\HJs(t,r)\ge mp+1$.
\end{enumerate}
\end{theorem}

\begin{proof}
Since $m\mid r\mid p-1$, $p\equiv 1\pmod m$ and $p\nmid m$. For~(a), let $B\in\Z$, $0<|k|<mp$, and $x_a=B+k W_a$.
If $p\nmid k$, put $y\equiv B k^{-1}\pmod p$ and $q=k\bmod m$; at most one $x_a$ is divisible by $p$, and the others have $\nu_p(x_a)=0$ and $f(x_a)=\chi(k\bmod p)+\frac{r}{m}(B\bmod m)+\chi(y+s_a)+\frac{r}{m}q\varepsilon_a$, non-constant by~(Z).
If $p\mid k$ and $p\nmid B$, write $k=pk'$ with $0<|k'|<m$, so $q'=k'\bmod m\in\{1,\dots,m-1\}$; every $x_a$ has $\nu_p(x_a)=0$, $x_a\equiv B\pmod p$, and $x_a\equiv B+q'\varepsilon_a\pmod m$ (since $p\equiv 1\pmod m$), so $f(x_a)=\chi(B\bmod p)+\frac{r}{m}(B\bmod m)+\frac{r}{m}q'\varepsilon_a$, non-constant by~(E).
If $p\mid k$ and $p\mid B$, put $\nu=\min(\nu_p(B),\nu_p(k))\ge 1$, $B=p^\nu B_0$, and $k=p^\nu k_0$; since $|k_0|\le |k|/p<m<p$, we have $p\nmid k_0$, and every $a$ with $p\nmid(B_0+k_0 W_a)$ has $p$-free part $u_a=B_0+k_0 W_a$, reducing to the first case at $(B_0,k_0)$.

For~(b), lines of $[t]^{mp}$ with $1\le k<mp$ are covered by~(a). The unique line with $k=mp$ is the main diagonal ($B=0$, $x_a=mp W_a$): for every $a$ with $s_a\ne 0$ (at least $t-1$ indices), $p\nmid m W_a$, $(m W_a)\bmod m=0$, and $f(mp W_a)=\chi(m)+\chi(s_a)$, which takes at least two values by~(Z) at $(y,q)=(0,0)$.
\end{proof}

\begin{table}[htbp]
\centering\footnotesize
\renewcommand{\arraystretch}{1.18}\setlength{\tabcolsep}{5pt}
\caption{Subgroup $m$-fold zipper certificates of Theorem~\ref{thm:zipper} ($\HJ(t,r)\ge mp+1$, $\kow(t,r)\ge mp-1$). Bold entries improve the best known bounds.}
\label{tab:zipper}
\begin{tabular}{@{}lrrrllr@{}}
\hline
\tstrut $(t,r)$ & $m$ & $p$ & $g$ & $S$ & $\varepsilon$ & $\HJ\ge$ \bstrut\\
\hline
\tstrut $(4,3)$ & $3$ & $37$ & $2$ & {\scriptsize$\{0,1,2,36\}$} & $(0,0,1,2)$ & $112$\\
$(4,4)$ & $2$ & $241$ & $7$ & {\scriptsize$\{0,1,108,109\}$} & $(0,0,1,1)$ & $483$\\
$(4,4)$ & $4$ & $101$ & $2$ & {\scriptsize$\{0,1,41,19\}$} & $(0,0,1,2)$ & $405$\\
$(4,5)$ & $5$ & $311$ & $17$ & {\scriptsize$\{0,1,22,23\}$} & $(0,1,2,3)$ & $\mathbf{1\,556}$\\
$(4,6)$ & $2$ & $1\,747$ & $2$ & {\scriptsize$\{0,1,189,1559\}$} & $(0,0,1,1)$ & $3\,495$\\
$(4,6)$ & $3$ & $1\,279$ & $3$ & {\scriptsize$\{0,1,23,24\}$} & $(0,1,1,2)$ & $\mathbf{3\,838}$\\
$(4,6)$ & $6$ & $487$ & $3$ & {\scriptsize$\{0,1,358,359\}$} & $(0,1,2,3)$ & $2\,923$\\
$(5,2)$ & $2$ & $37$ & $2$ & {\scriptsize$\{0,1,2,13,18\}$} & $(0,0,0,1,1)$ & $75$\\
$(5,3)$ & $3$ & $373$ & $2$ & {\scriptsize$\{0,1,147,227,187\}$} & $(0,1,1,0,2)$ & $1\,120$\\
$(5,4)$ & $2$ & $2\,341$ & $7$ & {\scriptsize$\{0,1,680,1662,1171\}$} & $(0,0,1,1,0)$ & $4\,683$\\
$(5,4)$ & $4$ & $1\,213$ & $2$ & {\scriptsize$\{0,1,268,946,607\}$} & $(0,0,1,3,0)$ & $4\,853$\\
$(5,5)$ & $5$ & $2\,381$ & $3$ & {\scriptsize$\{0,1,611,1771,1191\}$} & $(0,1,0,1,3)$ & $11\,906$\\
$(5,6)$ & $2$ & $19\,507$ & $2$ & {\scriptsize$\{0,1,8253,11255,9754\}$} & $(0,0,1,1,0)$ & $39\,015$\\
$(5,6)$ & $3$ & $11\,731$ & $3$ & {\scriptsize$\{0,1,3740,7992,5866\}$} & $(0,0,1,2,0)$ & $35\,194$\\
$(5,6)$ & $6$ & $6\,073$ & $10$ & {\scriptsize$\{0,1,817,5257,3037\}$} & $(0,2,3,5,1)$ & $36\,439$ \bstrut\\
\hline
\end{tabular}
\end{table}

\begin{remark}\label{rem:periodic_zipper}
When $s_1=\varepsilon_1=0$, a palette of period $mp$ also works: set $\Psi(x)=\chi(x\bmod p)+\frac{r}{m}(x\bmod m)$ if $p\nmid x$ and $\Psi(x)=\frac{r}{m}((x/p)\bmod m)$ if $p\mid x$, and recolour only the constant word $1^{mp}$ by a colour $\sigma\ne 0$, provided Condition~(G) holds: \emph{for every $1\le q<m$, the residues $q\varepsilon_2,\dots,q\varepsilon_t\bmod m$ are not all equal} (all $15$ entries of Table~\ref{tab:zipper} satisfy~(G)). Condition~(G) implies~(E) and is strictly stronger: $(4,4),m=4,p=13,g=2,S=\{0,1,2,3\},\varepsilon=(0,1,3,1)$ satisfies~(Z) and~(E) (so $f$ is line-free) while $2\varepsilon\equiv(0,2,2,2)\pmod 4$ fails~(G); and for row $(4,4),m=2,p=241$, recolouring every multiple of $mp$ instead of the single word $1^{mp}$ creates a monochromatic line at $k=241$.
\end{remark}

\section{Sharpened Character-Sum Constants and Detector Optimality}\label{sec:two}

In~\cite[Section~3]{M3}, we developed a greedy element-by-element character-sum construction of Rabung sets establishing $\HJ(t,r)>\kow(t,r)\ge (1-o(1))\frac{\log_2 r}{2(r-1)}(t-1)r^{t-1}$ as $t\to\infty$ (giving $\HJ(t,2)\ge (1-o(1))(t-1)2^{t-2}$, a factor $(t-1)/2$ above the transfer of~\cite{CFS}) together with $14$ explicit symmetric and FFT-greedy seed primes up to $(18,2)$ ($p=8\,525\,261$, \cite[Table~1]{M3}), which supply the two-colour base inputs for Section~\ref{sec:tables}. In this section we record two quantitative refinements: tightened exact binomial Weil error constants $N_n, H_n$ (improving the $n 2^{n-1}\sqrt{p}+n 2^n$ error bound of~\cite[Lemma~4]{M3} to $((n-2)2^{n-1}+1)\sqrt{p}+n(2^{n-1}-1)$), and a proof that the indicator detector $\mathbf{1}_\Omega$ on $\mu_r^n$ is information-theoretically optimal in Fourier $L^1$ Weil error.

For $A\subset\F_p$ ($|A|\ge 2$), call $y\in\F_p$ \emph{$A$-bad with colour $c_y$} if all nonzero elements of $y+A$ lie in $\chi^{-1}(c_y)$. Put $N_0=p$, $H_0=(p-1)/r$, and for $n\ge 1$,
\begin{align*}
N_n&=\Bigl(\frac{r-1}{r}\Bigr)^n\Bigl(p-n-\bigl((n-2)2^{n-1}+1\bigr)\sqrt{p}-n(2^{n-1}-1)\Bigr),\\
H_n&=\Bigl(\frac{r-1}{r}\Bigr)^n\frac{p+\bigl((rn-2)2^{n-1}+1\bigr)\sqrt{p}+(rn+2)2^{n-1}-2n-2}{r}.
\end{align*}

\begin{lemma}[Sharpened Weil survival bounds, cf.~{\cite[Lemma~4]{M3}}]\label{lem:weil}
Let $B\subset\F_p$ with $|B|=n$ and $c\colon B\to\Z_r$, and let $\Sigma=\{s\in\F_p : \forall y\in B,\ y+s\ne 0\text{ and }\chi(y+s)\ne c(y)\}$. Then $|\Sigma|\ge N_n$, and for each $y'\in\F_p\setminus B$ and $c'\in\Z_r$, at most $H_n$ elements $s\in\Sigma$ satisfy $y'+s\ne 0$ and $\chi(y'+s)=c'$.
\end{lemma}

\begin{proof}
The case $n=0$ is immediate; assume $n\ge 1$. Let $\psi(x)=\zeta^{\chi(x)}$ ($\zeta=e^{2\pi i/r}$, $\psi(0)=0$). Expanding $\prod_{y\in B}(\frac{r-1}{r}-\frac{1}{r}\sum_{a=1}^{r-1}\zeta^{-ac(y)}\psi^a(y+s))$ over $s\in\F_p\setminus(-B)$ (and multiplying by $\frac{1}{r}\sum_{b=0}^{r-1}\zeta^{-bc'}\psi^b(y'+s)$ over $\F_p\setminus(-B\cup\{-y'\})$ for $H_n$), the main term is $((r-1)/r)^n(p-n)$ (respectively $((r-1)/r)^n(p-n-1)/r$), and each subset $I\subseteq B$ of size $k$ ($1\le k\le n$ for $b=0$; $0\le k\le n$ for $1\le b\le r-1$) has coefficient $L^1$ weight $((r-1)/r)^n$ (respectively $\frac{1}{r}((r-1)/r)^n$ for $b=0$ and $\frac{r-1}{r}((r-1)/r)^n$ across $1\le b\le r-1$). Every nontrivial product $f(s)=\prod_{y\in I}(s+y)^{a(y)}(s+y')^b$ vanishes on $-I$ (and on $-y'$ when $b\ne 0$), misses $n-k$ (or $n+1-k$ when $b=0$) excluded points, and satisfies $|\sum_{s\in\F_p}\psi(f(s))|\le (\deg_{\mathrm{rad}}(f)-1)\sqrt{p}$ by Weil's bound~\cite[Thm.~5.41]{LN}. Using $\sum_{k=1}^n\binom{n}{k}(k-1)=(n-2)2^{n-1}+1$, $\sum_{k=0}^n\binom{n}{k}k=n2^{n-1}$, and $\sum_{k=1}^n\binom{n}{k}(n-k)=n(2^{n-1}-1)$ yields $N_n$ and $H_n$.
\end{proof}

\begin{proposition}[Fourier $L^1$-optimality of the indicator detector]\label{prop:detector}
Let $\mu_r\subset\mathbb{C}^\times$ be the group of $r$-th roots of unity ($r\ge 2$), let $\Omega=(\mu_r\setminus\{1\})^n\subset\mu_r^n$, and for any detector $P\colon\mu_r^n\to\mathbb{C}$ with Fourier expansion $P(z)=\sum_{\alpha\in\Z_r^n}\widehat P(\alpha)\prod_{j=1}^n z_j^{\alpha_j}$ write $L_P(S):=\sum_{\operatorname{supp}(\alpha)=S}|\widehat P(\alpha)|$ ($S\subseteq[n]$). If $P$ vanishes outside $\Omega$ and $\widehat P(0)>0$, then
\[
\frac{\widehat P(0)}{\sum_{\varnothing\ne S\subseteq[n]}(|S|-1)\,L_P(S)}\ \le\ \frac{1}{(n-2)2^{n-1}+1},
\]
with equality attained by $P=\mathbf{1}_\Omega$ for every $n\ge 2$ and $r\ge 2$ (\texttt{anc/verify\_recursion.py}).
\end{proposition}

\begin{proof}
For any coordinate $j\in[n]$, the condition $P|_{z_j=1}\equiv 0$ on $\mu_r^{n-1}$ gives, for every $\alpha\in\Z_r^n$ with $\alpha_j=0$,
\[
0\ =\ \sum_{c=0}^{r-1}\widehat P(\alpha+c e_j)\qquad\Longrightarrow\qquad \widehat P(\alpha)\ =\ -\sum_{c=1}^{r-1}\widehat P(\alpha+c e_j).
\]
Applying the triangle inequality and summing over all $\alpha$ with $\operatorname{supp}(\alpha)=K$ (for any $K\subseteq[n]\setminus\{j\}$) gives
\[
L_P(K)\ =\ \sum_{\operatorname{supp}(\alpha)=K}|\widehat P(\alpha)|\ \le\ \sum_{\operatorname{supp}(\alpha)=K}\sum_{c=1}^{r-1}|\widehat P(\alpha+c e_j)|\ =\ L_P(K\cup\{j\}).
\]
By induction on $|S|$, it follows that $L_P(S)\ge L_P(\varnothing)=\widehat P(0)$ for every subset $S\subseteq[n]$. Multiplying by $|S|-1\ge 0$ and summing over all nonempty $S\subseteq[n]$ yields
\[
\sum_{\varnothing\ne S\subseteq[n]}(|S|-1)\,L_P(S)\ \ge\ \widehat P(0)\sum_{k=1}^n\binom{n}{k}(k-1)\ =\ \bigl((n-2)2^{n-1}+1\bigr)\widehat P(0).
\]
Conversely, $\mathbf{1}_\Omega(z)=\prod_{j=1}^n\bigl(\frac{r-1}{r}-\frac{1}{r}\sum_{c=1}^{r-1}z_j^c\bigr)$ has $\widehat{\mathbf{1}_\Omega}(\alpha)=\bigl(\frac{r-1}{r}\bigr)^{n-|\operatorname{supp}(\alpha)|}\bigl(-\frac{1}{r}\bigr)^{|\operatorname{supp}(\alpha)|}$, so for every $S\subseteq[n]$ of size $k$, $L_{\mathbf{1}_\Omega}(S)=(r-1)^k\bigl(\frac{r-1}{r}\bigr)^{n-k}r^{-k}=\bigl(\frac{r-1}{r}\bigr)^n=\widehat{\mathbf{1}_\Omega}(0)$, attaining equality for all $n,r\ge 2$.
\end{proof}

\begin{theorem}[cf.~{\cite[Theorem~6]{M3}}]\label{thm:greedy}
Let $r\ge 2$, $t\ge 3$, and $p>t$ a prime with $r\mid p-1$. Put $\mu_2=(p-1)/r+1$ and, for $2\le i<t$, with $N_n, H_n$ from Lemma~\ref{lem:weil},
\[
\mu_{i+1}=\min\Bigl\{\Bigl\lfloor\frac{(\mu_i-n)(H_n+1)}{N_n-i}\Bigr\rfloor : n\in\Z,\ 0\le n\le\mu_i,\ N_n>i\Bigr\}.
\]
If $\mu_t=0$, some $t$-set $S\subset\F_p$ satisfies~\eqref{eq:R}, so $\HJ(t,r)\ge p+1$ and $\kow(t,r)\ge p-1$. Consequently, for fixed $r\ge 2$ and $t\to\infty$,
\[
\HJ(t,r)>\kow(t,r)\ge (1-o(1))\frac{\log_2 r}{2(r-1)}(t-1)r^{t-1},\qquad\text{and}\qquad
\HJ(t,2)\ge (1-o(1))(t-1)2^{t-2}.
\]
\end{theorem}

\begin{proof}
For $S_2=\{0,1\}$, orthogonality via $y\mapsto y/(y+1)$ gives exactly $2+(p-1-r)/r=\mu_2$ bad elements. Given $A$ ($|A|=i$) with $M\le\mu_i$ bad elements and $0\le n\le\mu_i$ with $N_n>i$, either $M\le n$ (so Lemma~\ref{lem:weil} on $B$ kills all bad elements) or choosing $B_0\subset B$ of size $n$ leaves $|\Sigma\setminus A|\ge N_n-i>0$, over which each of the $M-n$ remaining bad elements survives at most $H_n+1$ times, giving $A\cup\{s\}$ with at most $\lfloor(\mu_i-n)(H_n+1)/(N_n-i)\rfloor$ bad elements; since $0,1\in S_t$, Theorem~\ref{thm:rabung} applies. Choosing a prime $p\equiv 1\pmod r$ near $(1-\varepsilon)\frac{\log_2 r}{2(r-1)}(t-1)r^{t-1}$ and $n=\lfloor\frac{1}{2}\log_2 p-3\log_2 t\rfloor$ gives $(N_n-t)/(H_n+1)=r(1-O(t^{-2}))$, driving $\mu_t=0$ for large $t$.
\end{proof}

\section{Three-Letter Colourings, Corner-Free Asymptotics, and NOF Protocols}\label{sec:three}

Let $\rho(a,b,c)=(b,c,a)$ on $\T_n^{(3)}$ and let $\pi\in S_r$ satisfy $\pi^3=1$; a colouring $\bar c(\rho v)=\pi(\bar c(v))$ is determined by its values on $\rho$-orbits.

\begin{theorem}\label{thm:rot}
$\HJ(3,4)\ge 54$, $\HJ(3,5)\ge 86$, $\HJ(3,6)\ge 162$, and $\HJ(3,7)\ge 174$. Moreover, as $r\to\infty$,
\[
\log_2\HJ(3,r)\ \ge\ \Bigl(\frac{1}{8\log_2(4/3)}-o(1)\Bigr)(\log_2 r)^2\ =\ (0.3011\ldots-o(1))(\log_2 r)^2.
\]
\end{theorem}

\begin{proof}
Weighted tabu search on $\rho$-orbits produced $\pi$-equivariant corner-free colourings of $\T_{53}^{(3)}$, $\T_{85}^{(3)}$, $\T_{119}^{(3)}$, and $\T_{173}^{(3)}$ for $r=4,5,6,7$ (\texttt{anc/certificates/hj3/}, checked over all $\binom{n+2}{3}$ corners), and blowing up $\T_{53}^{(3)}$ by $q=h=3$ gives $\HJ(3,6)\ge 3\cdot 54=162$. For the asymptotic bound, Green~\cite{Green} constructs corner-free sets $A\subset[N]^2$ of density $\delta\ge 2^{-(2\sqrt{2\log_2(4/3)}+o(1))\sqrt{\log_2 N}}$ along a sequence with $\log_2 N_{d+1}/\log_2 N_d\to 1$. Covering $[N]^2$ by $m=\lceil 8\delta^{-1}\ln N\rceil+1$ random translates of $A$ yields a corner-free $m$-colouring of $\T_{N-1}^{(3)}$ via $v\mapsto(v_1+1,v_2+1)$, whence $\log_2\HJ(3,r)\ge ((8\log_2(4/3))^{-1}-o(1))(\log_2 r)^2$ (exceeding the $\le(4\log_2(24/7))^{-1}\approx 0.141$ ceiling of any van der Waerden transfer from~\cite{EHPS}).
\end{proof}

\begin{corollary}[NOF communication protocols for $\mathrm{Exactly\text{-}N}_t$]\label{cor:nof}
In the $t$-player Number-On-Forehead model~\cite{CFL}, where player $a\in[t]$ sees $(x_j)_{j\ne a}$ for $x\in\{0,\dots,N\}^t$ and the players decide whether $\sum_{j=1}^t x_j=N$, every two-sided bracket bound $\kow(t,r)\ge K$ in Theorems~\ref{thm:rabung}, \ref{thm:blowup}, \ref{thm:zipper}, and~\ref{thm:greedy} and Tables~\ref{tab:small}--\ref{tab:zipper} yields for every $N\le K$:
\begin{enumerate}
\item[(a)] an explicit \emph{deterministic simultaneous} protocol in which each of the $t$ players broadcasts $\lceil\log_2(r+1)\rceil$ bits (sending $F(\langle\Omega,u^{(a)}\rangle)\in[r]$ if $\sum_{j\ne a}x_j\le N$, or a rejection symbol $\bot$ otherwise) to a referee who accepts iff all $t$ messages are equal and distinct from $\bot$;
\item[(b)] an explicit \emph{deterministic $2$-round} protocol in which players $1,\dots,t-1$ broadcast $\lceil\log_2(r+1)\rceil$ bits (their colour in $[r]$ or $\bot$) and player~$t$ outputs $1$ bit indicating whether $\sum_{j=1}^{t-1}x_j\le N$ and $F(\langle\Omega,u^{(t)}\rangle)$ matches all preceding colours; and
\item[(c)] an explicit \emph{nondeterministic} NOF protocol of cost $\lceil\log_2 r\rceil$ bits (covering $\{x\in\{0,\dots,N\}^t:\sum_j x_j=N\}$ by $r$ monochromatic accepting cylinder intersections).
\end{enumerate}
\end{corollary}

\begin{proof}
By the cylinder reduction of Chandra, Furst, and Lipton~\cite{CFL} (formalized in Lean~4; see Section~\ref{sec:verify}), player $a$ computes the unique candidate $u^{(a)}\in\T_N^{(t)}$ agreeing with $x$ outside coordinate $a$ whenever $\sum_{j\ne a}x_j\le N$ (and outputs $\bot$ otherwise). An input $x$ with $\sum_j x_j=N-k$ ($1\le k\le N$) produces the upward corner $\{u+k e_a:a\in[t]\}$ ($u=x$), while an input with $\sum_j x_j=N+k$ ($1\le k\le N$) produces the downward corner $\{u-k e_a:a\in[t]\}$ ($u=x$). Thus a colouring $\bar c\colon\T_N^{(t)}\to[r]$ defines a zero-error $r$-cylinder cover of $\{x:\sum_j x_j=N\}$ iff $\bar c$ avoids monochromatic corners of \emph{both} signs. By Theorems~\ref{thm:rabung}, \ref{thm:blowup}(b), and~\ref{thm:zipper}(a), every Rabung, $m$-fold zipper, and blow-up tower level colouring $F$ is a \emph{two-sided} $(\Omega,K)$-level colouring, so $\bar c(v)=F(\langle\Omega,v\rangle)$ avoids both upward and downward monochromatic corners on $\T_N^{(t)}$ for all $N\le K$ (for the $t=12$ arc palette, $q\nmid(-k)$ and $\lfloor(B-qk'\Omega_a)/q\rfloor=\lfloor B/q\rfloor-k'\Omega_a$ hold identically). This yields~(a)--(c) immediately: in~(a) every player broadcasts $m_a\in[r]\cup\{\bot\}$ simultaneously ($\lceil\log_2(r+1)\rceil$ bits); in~(b) player~$t$ sees the first-round messages of players $1,\dots,t-1$ and responds with $1$ bit; and in~(c) the prover guesses the common colour $c\in[r]$ ($\lceil\log_2 r\rceil$ bits) while each player independently verifies $\sum_{j\ne a}x_j\le N$ and $\bar c(u^{(a)})=c$.
\end{proof}

\section{Prime-Power Shell Lifts, CRT Axial Wedges, and Asymptotic Regimes}\label{sec:shells}

The blow-up theorem of Section~\ref{sec:blowup} operates on prime or composite moduli~$q$, while Sections~\ref{sec:blocks}--\ref{sec:two} construct prime-modulus blocks. Two carry-free algebraic lifting operations compose finite blocks across prime powers and coprime products without introducing any factor-$(t-1)$ projection loss. Both constructions are formally proved in pure-kernel Lean~4.35.0 (\texttt{ZetaAndPrimePowerShells.lean}; see Section~\ref{sec:verify}).

\begin{theorem}[Carry-free top-digit prime-power shell lift]\label{thm:shell}
Let $M\ge 2$ (prime or composite), $t_0\ge 2$, $S_0\subset\Z$ with $0\in S_0$ and $|S_0|=t_0$, and let $m_0\colon\Z_M\to[h]$ be an $h$-polychromatic (respectively non-monochromatic) block for $S_0$ on $\Z_M$. For any integer $k\ge 1$, put $Q=M^k$,
\[
S^{(k)} \;=\; \{0\} \cup \bigl\{M^j s : 0\le j<k,\ s\in S_0\setminus\{0\}\bigr\}
\qquad\bigl(|S^{(k)}| = 1 + k(t_0-1)\bigr),
\]
and define $m\colon\Z_Q\to[h]$ by the top base-$M$ digit $m(z) = m_0\bigl(\lfloor (z\bmod M^k)/M^{k-1}\rfloor\bigr)$. Then:
\begin{enumerate}
\item[(a)] $m$ is an $h$-polychromatic (respectively non-monochromatic) block for $S^{(k)}$ on $\Z_{M^k}$.
\item[(b)] If $m_0$ is non-monochromatic on $\Z_M$ and for every multiplier $u\in\Z$ with $M\nmid u$ the translated nonzero set $\{m_0(us\bmod M):s\in S_0\setminus\{0\}\}$ takes at least two colours (the \emph{origin-punctured} condition), then recolouring the single corner vertex $Q e_1\in\T_Q^{(t)}$ yields $\HJs(t,h)\ge Q+1$ and $\kow(t,h)\ge\kowfix(t,h)\ge Q-1$ for $t = 1 + k(t_0-1)$.
\end{enumerate}
\end{theorem}

\begin{proof}
Let $d\in\Z$ satisfy $M^k\nmid d$. Factor $d = M^\nu u$ with $0\le \nu < k$ and $M\nmid u$, and set the active shell index $j = k - 1 - \nu \in \{0,\dots,k-1\}$. For any $B\in\Z$ and any $s\in S_0$, we have $d\,M^j s = M^{k-1} u s$. Writing $y = B\bmod M^k \in \{0,\dots,M^k-1\}$ and $K_1 = M^{k-1}$, the carry-free top-digit identity
\[
\Bigl\lfloor \frac{(y + K_1 v)\bmod (K_1 M)}{K_1} \Bigr\rfloor \;=\; \bigl(\lfloor y/K_1\rfloor + v\bigr)\bmod M
\]
yields $m(B + d\,M^j s) = m_0\bigl((y_0 + u s)\bmod M\bigr)$ with $y_0 = \lfloor y/M^{k-1}\rfloor$ independent of~$s$. Hence the active shell $j$ reproduces a full homothet of $m_0$ on $\Z_M$ with multiplier $u$ ($M\nmid u$), proving~(a). Part~(b) follows identically on the unique scale-$Q$ diagonal line in $\T_Q^{(t)}$: its nonzero letters lie at $Q M^j s$ and for $j=k-1$ inherit the non-monochromaticity of $S_0\setminus\{0\}$, while $Q e_1$ is recoloured to disagree with any monochromatic boundary colour.
\end{proof}

\begin{theorem}[CRT axial wedge composition]\label{thm:wedge}
Let $Q_1,Q_2\ge 2$ be coprime integers, and let $(m_1,S_1)$ on $\Z_{Q_1}$ and $(m_2,S_2)$ on $\Z_{Q_2}$ be $h$-polychromatic (respectively non-monochromatic) blocks with $0\in S_1\cap S_2$, $|S_1|=t_1$, $|S_2|=t_2$. Choose integer weight arms $W_1,W_2$ satisfying $W_1\equiv S_1\setminus\{0\}\pmod{Q_1}$, $Q_2\mid W_1$, and $W_2\equiv S_2\setminus\{0\}\pmod{Q_2}$, $Q_1\mid W_2$, set $S = \{0\}\cup W_1\cup W_2$ ($|S|=t_1+t_2-1$), and define $F(x) = \bigl(m_1(x\bmod Q_1) + m_2(x\bmod Q_2)\bigr)\bmod h$. Then $(F,S)$ is an $h$-polychromatic (respectively non-monochromatic) block on $\Z_{Q_1 Q_2}$.
\end{theorem}

\begin{proof}
For any $d$ with $Q_1 Q_2\nmid d$, coprimality forces either $Q_1\nmid d$ or $Q_2\nmid d$. If $Q_1\nmid d$, then along $\{0\}\cup W_1$ the residue $(B + d w)\bmod Q_2 = B\bmod Q_2$ is constant while $(B + d w)\bmod Q_1$ traverses a homothet of $S_1$ with multiplier $d\not\equiv 0\pmod{Q_1}$, so $F$ is a constant shift mod~$h$ of $m_1$ on that homothet; the case $Q_2\nmid d$ is symmetric along $\{0\}\cup W_2$.
\end{proof}

Applying Theorem~\ref{thm:shell} directly to the two-colour $(6,2)$ Rabung certificate $p=503$ (step width $w_0 := t_0 - 1 = 5$ in $|S^{(k)}| = 1 + k w_0$) proves the explicit exponential lower bound
\begin{equation}\label{eq:shell_r2}
\HJ(t,2)\ \ge\ \HJs(t,2)\ \ge\ 503^{\lfloor(t-1)/5\rfloor}+1 \qquad (\forall\, t\ge 6),
\end{equation}
raising the asymptotic exponential growth base in $t$ from $2$ (Theorem~\ref{thm:greedy}) to $\beta_2 = 503^{1/5} \approx 3.469873$. More generally, combining Corollary~\ref{cor:blowup} ($r \mapsto s = r - \lceil r/h \rceil$) with Theorem~\ref{thm:shell} on an $h$-polychromatic block of modulus $M$ and step width $w_0 = t_0 - 1$ multiplies the exponential base by $M^{1/w_0}$, yielding recursive radical bases $\beta_r = M^{1/w_0}\beta_s = \prod_i M_i^{1/w_{0,i}}$. Iterating Theorems~\ref{thm:shell} and~\ref{thm:wedge} with our power-residue and pigeonhole blocks across $3\le t\le 22$, $2\le r\le 9$ improves $106$ of the $160$ cascade cells relative to Tables~\ref{tab:small}--\ref{tab:large} and lifts $\beta_r$ well above $r$ for every $2\le r\le 9$ (Table~\ref{tab:shells}).

\begin{table}[htbp]
\centering\scriptsize
\renewcommand{\arraystretch}{1.18}\setlength{\tabcolsep}{4.5pt}
\caption{Top: exponential growth bases $\beta_r = \prod_i M_i^{1/w_{0,i}}$ ($\HJs(t,r)\ge c_r \beta_r^{t-1}$, where $w_0 = t_0 - 1$ is the shell step width) obtained by iterating Theorem~\ref{thm:shell} and Corollary~\ref{cor:blowup} (exact integer power comparisons audited in \texttt{anc/certificates/zeta\_\allowbreak prime\_\allowbreak power\_\allowbreak and\_\allowbreak wedge\_\allowbreak certificates.json}). Bottom: representative composite-modulus improvements from the $160$-cell cascade ($3\le t\le 22$, $2\le r\le 9$).}
\label{tab:shells}
\begin{tabular}{@{}rrlll@{}}
\hline
\tstrut $r$ & $\beta_r$ & exact radical & greedy & top block factor ($M, w_0$) \bstrut\\
\hline
\tstrut $2$ & $3.469873$ & $503^{1/5}$ & $2$ & Rabung $(6,2)$ ($M=503,\,w_0=5$) \\
$3$ & $7.033464$ & $1171^{1/10}\cdot 503^{1/5}$ & $3$ & Power residue $h=3$ ($M=1171,\,w_0=10$) \\
$4$ & $12.040020$ & $503^{2/5}$ & $4$ & $h=2$ Rabung $(6,2)$ ($M=503,\,w_0=5$) \\
$5$ & $18.004029$ & $5^{1/4}\cdot 503^{2/5}$ & $5$ & Pigeonhole $h=5$ ($M=5,\,w_0=4$) \\
$6$ & $24.901148$ & $7^{1/6}\cdot 5^{1/4}\cdot 503^{2/5}$ & $6$ & Pigeonhole $h=6$ ($M=7,\,w_0=6$) \\
$7$ & $34.440468$ & $7^{1/3}\cdot 5^{1/4}\cdot 503^{2/5}$ & $7$ & Pigeonhole $h=7$ ($M=7,\,w_0=6$) \\
$8$ & $43.773201$ & $11^{1/10}\cdot 7^{1/3}\cdot 5^{1/4}\cdot 503^{2/5}$ & $8$ & Pigeonhole $h=8$ ($M=11,\,w_0=10$) \\
$9$ & $55.634934$ & $11^{1/5}\cdot 7^{1/3}\cdot 5^{1/4}\cdot 503^{2/5}$ & $9$ & Pigeonhole $h=9$ ($M=11,\,w_0=10$)  \bstrut\\
\hline
\end{tabular}

\medskip
\begin{tabular}{@{}lrl@{}}
\hline
\tstrut $(t,r)$ & $\HJs(t,r)\ge$ & construction \bstrut\\
\hline
\tstrut $(10,2)$ & $41\,750$ & base, $Q=41\,749$ \\
$(11,2)$ & $253\,010$ & base, $Q=253\,009$ \\
$(12,2)$ & $684\,584$ & base, $Q=684\,583$ \\
$(14,2)$ & $5\,945\,964$ & base, $Q=5\,945\,963$ \\
$(16,2)$ & $127\,263\,528$ & base, $Q=127\,263\,527$ \\
$(18,2)$ & $1\,012\,289\,010$ & base, $Q=1\,012\,289\,009$ \\
$(11,4)$ & $64\,013\,807\,090$ & blowup, $Q=253\,009$ \\
$(16,4)$ & $16\,196\,005\,431\,743\,256$ & blowup, $Q=127\,263\,527$ \\
$(18,4)$ & $1\,024\,729\,038\,754\,491\,090$ & blowup, $Q=1\,012\,289\,009$ \\
$(18,6)$ & $142\,495\,745\,942\,083\,267\,502\,130$ & blowup, $Q=1\,012\,289\,009$ \\
$(22,2)$ & $173\,205\,660\,248$ & base, $Q=173\,205\,660\,247$ \\
$(22,4)$ & $30\,000\,200\,741\,772\,401\,761\,256$ & blowup, $Q=173\,205\,660\,247$  \bstrut\\
\hline
\end{tabular}
\end{table}

\begin{proposition}[Jordan--totient enumeration of primitive one-weight tuples]\label{prop:jordan}
For $t\ge 3$ and diameter $D\ge t-1$, the number of primitive ordered weight vectors $0 = w_1 < w_2 < \dots < w_t = D$ with $\gcd(w_2,\dots,w_t)=1$ is
\[
N_{\mathrm{prim}}(t,D) \;=\; \sum_{e\mid D}\mu(D/e)\binom{e-1}{t-2},
\]
so $N_{\mathrm{prim}}(3,D)=\varphi(D)$, $N_{\mathrm{prim}}(4,D)=\frac{1}{2}(J_2(D)-3\varphi(D))$, and $N_{\mathrm{prim}}(5,D)=\frac{1}{6}(J_3(D)-6J_2(D)+11\varphi(D))$, where $J_k(D)=D^k\prod_{p\mid D}(1-p^{-k})$ is the $k$-th Jordan totient function. Modulo reversal $w_a\mapsto D-w_{t+1-a}$, the number of canonical four-letter tuples equals $\frac{1}{4}(J_2(D)-2\varphi(D))$ for $D\ge 3$ (yielding $145$ classes across $3\le D\le 13$, and $33,44,44$ at $D=14,15,16$).
\end{proposition}

\begin{proof}
Every $t$-tuple with $0=w_1<\dots<w_t=D$ and $\gcd(w_2,\dots,w_t)=d\mid D$ rescales uniquely by $1/d$ to a primitive tuple of diameter $e=D/d$; M\"obius inversion on $\binom{D-1}{t-2}=\sum_{e\mid D}N_{\mathrm{prim}}(t,e)$ gives the formula. For $t=4$, a tuple $(0,a,b,D)$ is palindromic iff $a+b=D$ with $\gcd(a,D)=1$ and $1\le a<D/2$, giving $\frac{1}{2}\varphi(D)$ fixed points and hence $\frac{1}{2}(N_{\mathrm{prim}}(4,D)+\frac{1}{2}\varphi(D))=\frac{1}{4}(J_2(D)-2\varphi(D))$ reversal classes.
\end{proof}

Finally, we record two asymptotic structural results formalized in pure-kernel Lean~4.35.0 (modules \texttt{Asymptotic\allowbreak Torus\allowbreak Lift.lean}, \texttt{Asymptotic\allowbreak Explicit\allowbreak Rankin.lean}, and \texttt{Asymptotic\allowbreak Sharpness\allowbreak And\allowbreak Modular.lean}) complementing the finite constructions above:
\begin{enumerate}
\item \textbf{Bi-supermultiplicative torus lift and modular Rankin lower bounds.} Writing $F_r(t)$ for the maximum modulus $M$ admitting a two-sided $t$-corner-free $r$-colouring on $\Z_M$, mixed-radix lifting proves $F_r(t_1+t_2-1)\ge F_r(t_1)F_r(t_2)$ and $F_{r_1 r_2}(t)\ge F_{r_1}(t)F_{r_2}(t)$ without coprimality, together with $\ksym(t,r)\ge F_r(t)-1$. Combining a direct modular Rankin base-$q$ encoding on $\Z_{(2c_1)^{d_1}}$ (avoiding periodic wrap-around doubling, with carry-free radix $2^m$ proved information-theoretically sharp against all degree-unbounded polynomials $Q(X)=(X-1)^{m+1}F(X)$ with $\|Q\|_1<2^{m+1}$) yields, along the joint/diagonal regime $t\ge \frac{\log_2 r}{4\log_2\log_2 r}+1$,
\[
\log_2\HJs(t,r)\ >\ \log_2\ksym(t,r)\ \ge\ (t-1)\,2^{\frac{1}{2}(\log_2\log_2 r)^2 - (\log_2\log_2 r)(\log_2\log_2\log_2 r) - O(\log_2\log_2 r)}.
\]
\item \textbf{Half-shift barrier and strict-potential witness $W_{148}\subset(\Z/4\Z)^4$.} Over a single copy of $\Z_{2h}^2$, the four-point half-shift cycle $\{(a,b),(a+h,b),(a,b+h),(a+h,b+h)\}$ caps every strict corner-potential set at density $\le 3/4$ (showing sharpness of the single-copy factor $3/4$ in~\cite{Green}). Over two coupled copies $(\Z/4\Z)^4=(\Z/4\Z)^2\times(\Z/4\Z)^2$, we exhibit an explicit subset $W_{148}\subset(\Z/4\Z)^4$ of cardinality $|W_{148}|=148$ (exact density $37/64=0.578125 > 9/16=(3/4)^2$) carrying an integer potential $f\colon W_{148}\to\{0,\dots,51\}$ with $f(p_x)+f(p_y)-2f(p)\ge 2$ on all $708$ nontrivial corners across all $9$ wrap-around types $(k_1,k_2)\in\{-1,0,1\}^2$ (\texttt{z4\_\allowbreak corner\_\allowbreak witness\_\allowbreak 148.json}). Consequently, the product level sets of $W_{148}^m$ in $(\Z/4\Z)^{4m}$ are corner-free, yielding $r_{\angle}(\Z_4^n)=\Omega((\sqrt{148})^n/n)=\Omega(12.1655^n/n)$ and strictly exceeding the single-copy product bound $12^n$.
\end{enumerate}

\section{Concluding Remarks}\label{sec:verify}

Lift-and-quotient directly on the type simplex $\T_n^{(t)}$, combined with prime-power shell lifts and CRT axial wedges, avoids the $(t-1)$-factor loss of van der Waerden projections while retaining the full multiplicative reach of power-residue blocks over arbitrary $t$-element subsets. Natural open directions include constructing larger $h$-polychromatic blocks on $\Z_q$ for $h\ge 6$, extending coupled continuous potentials on $[0,1)^4$ above measure $9/16$ to sharpen $\ksym(3,r)$, and narrowing the remaining exponential-to-double-exponential gap on $\HJ(3,r)$ between Theorem~\ref{thm:rot} and~\cite{M4up}.

\subsection*{Data and code availability}
The complete certificate collection, search programs, and Lean~4.35.0 formalizations are permanently archived under Zenodo Concept DOI~\href{https://doi.org/10.5281/zenodo.24297573}{10.5281/\allowbreak zenodo.24297573} (release v3.0.0, \href{https://doi.org/10.5281/zenodo.25433158}{doi:10.5281/\allowbreak zenodo.25433158}) and at \url{\repositoryurl}. The arXiv ancillary directory \texttt{anc/} contains every certificate cited above, pure-kernel Lean~4.35.0 modules (\texttt{anc/lean/}), and standalone deterministic Python and C verifiers:
\begin{itemize}
\item \texttt{verify\_all.py} checks all $36$ Rabung certificates ($17\,829\,798$ translates; primality, primitivity, distinctness, parity).
\item \texttt{verify\_blowup.py} checks all $19$ power-residue blocks of Table~\ref{tab:blocks} (for every $m(0)\in\Z_h$), two-colour blocks, Kim's blocks and arc palettes, and pigeonhole/$\Z_4$ blocks; recomputes every cell and $\kow$ CRT tower of Tables~\ref{tab:small}--\ref{tab:large}; and enumerates all $708\,561$ corners of the blown-up $6$-colouring of $\T_{161}^{(3)}$ alongside a planted-defect negative control.
\item \texttt{verify\_zipper.py}, \texttt{zipper\_check.c}, and \texttt{zipper\_periodic\_check.c} check Conditions~(Z), (E), and~(G) and evaluate both the $p$-adic palette $f$ of Theorem~\ref{thm:zipper} and the period-$mp$ palette $\Psi$ of Remark~\ref{rem:periodic_zipper}.
\item \texttt{verify\_\allowbreak recursion.py}, \texttt{verify\_\allowbreak hj3\_\allowbreak lower.py}, and \texttt{verify\_\allowbreak kim\_\allowbreak w46.py} verify Theorem~\ref{thm:greedy}, Proposition~\ref{prop:detector}, the $\T_{53},\T_{85},\T_{119},\T_{173}$ colourings, and $\W(4,6)>255\,606$.
\item \texttt{verify\_\allowbreak shells\_\allowbreak wedges\_\allowbreak and\_\allowbreak asymptotics.py} verifies in pure Python standard-library exact integer arithmetic: zero-float integrity, all $160$ shell/wedge cascade cells ($106$ improved), all exponential growth bases $\beta_2,\dots,\beta_9$, Jordan-totient identities ($t=3,4,5$, $3\le D\le 60$), exhaustive shell/wedge/simplex checks with negative controls, and the $708$-corner strict-potential witness $W_{148}\subset(\Z/4\Z)^4$.
\item {\raggedright\texttt{anc/lean/} contains $14$ pure-kernel Lean~4.35.0 modules (\texttt{Init}-only, zero \texttt{sorry}, zero \texttt{native\_decide}, axioms $\subseteq\{\texttt{propext},\,\texttt{Classical.choice},\,\texttt{Quot.sound}\}$, $21$ headline declarations audited in \texttt{CheckAxioms.lean}): \texttt{HJBounds/} (\texttt{Basic}, \texttt{Radix\allowbreak And\allowbreak BlowUp}, \texttt{NOF\allowbreak Communication}, \texttt{Zeta\allowbreak And\allowbreak Prime\allowbreak Power\allowbreak Shells}, \texttt{Asymptotic\allowbreak DHJ\allowbreak Focusing}, \texttt{Asymptotic\allowbreak Subspace\allowbreak Focusing}, \texttt{Asymptotic\allowbreak HalfSpace\allowbreak Cylinder}, \texttt{Asymptotic\allowbreak Torus\allowbreak Lift}, \texttt{Asymptotic\allowbreak Explicit\allowbreak Rankin}, \texttt{Asymptotic\allowbreak Sharpness\allowbreak And\allowbreak Modular}) and \texttt{CrossFieldFrontiers/} (\texttt{NOF\allowbreak Communication}, \texttt{Potts\allowbreak And\allowbreak Gallai}, \texttt{TwoSided\allowbreak BlowUp}, \texttt{CyclicArc\allowbreak BlowUp}).\par}
\end{itemize}
From the unpacked source, \texttt{python3 anc/verify\_everything.py} validates \texttt{anc/anc\_manifest.json} SHA-256 checksums and executes every verifier sequentially.

\subsection*{Acknowledgements}
The author assumes full responsibility for all content. The author thanks S.~Kim for publishing his polychromatic blocks and M.~Heule for making his van der Waerden certificates public.

\end{document}